\documentclass[11pt,a4paper]{article}

\usepackage[T1]{fontenc}
\usepackage[utf8]{inputenc}
\usepackage{lmodern}
\usepackage{microtype}
\usepackage[a4paper,margin=30mm]{geometry}
\usepackage{amsmath,amssymb,amsthm,mathtools}
\usepackage{enumitem}
\usepackage[hidelinks]{hyperref}

\newtheorem{theorem}{Theorem}[section]
\newtheorem{proposition}[theorem]{Proposition}
\newtheorem{lemma}[theorem]{Lemma}
\newtheorem{corollary}[theorem]{Corollary}
\theoremstyle{definition}
\newtheorem{definition}[theorem]{Definition}
\newtheorem{example}[theorem]{Example}
\theoremstyle{remark}
\newtheorem{remark}[theorem]{Remark}

\newcommand{\C}{\mathbb C}
\newcommand{\Q}{\mathbb Q}

\newcommand{\Z}{\mathbb Z}
\newcommand{\EP}{\operatorname{EP}}
\newcommand{\Ann}{\operatorname{Ann}}
\newcommand{\Th}{\operatorname{Th}}
\newcommand{\Fh}{\operatorname{Fh}}
\newcommand{\Sat}{\operatorname{Sat}}
\newcommand{\cl}{\overline}

\title{Two Obstructions to Spectral Synthesis\\
on Locally Compact Abelian Groups}
\author{L\'aszl\'o Sz\'ekelyhidi\\[2pt]
\small Institute of Mathematics, University of Debrecen, Debrecen, Hungary\\
\small\texttt{szekely@science.unideb.hu}}
\date{}

\begin{document}
\maketitle

\begin{abstract}
Let $V$ be a variety on a locally compact abelian group.  We give an exact
ideal-theoretic formulation of the obstruction to synthesizability of $V$.
There are two possible types of witness.  The first is a nonzero convolution
image of $V$ without an exponential; the second is a convolution image which
does contain an exponential, but in which the exponential-polynomial part of
$V$ is invisible.  Two canonical hulls of the annihilator ideal separate these
defects.  The same formulation, applied to all subvarieties,
characterizes spectral analysis and spectral synthesis.  An elementary
discrete example shows that the second obstruction is genuine: spectral
analysis does not imply synthesizability on arbitrary discrete abelian groups.
The classical group-wide results are also expressed in terms of the two hulls.
\end{abstract}



\section{Introduction}

Let $G$ be a locally compact abelian group, and let $\mathcal C(G)$ be the
space of all continuous complex valued functions on $G$, endowed with the
compact-open topology.  A \emph{variety} on $G$ is a closed
translation-invariant complex linear subspace of $\mathcal C(G)$.  The central
question is whether a given variety is generated, after closure, by its
exponential polynomials.  The corresponding hereditary question is spectral
synthesis.

We denote by $\mathcal M_c(G)$ the convolution algebra of compactly
supported complex regular Borel measures on $G$.  It is the dual of
$\mathcal C(G)$ and carries the corresponding weak-star topology.  An
\emph{exponential} is a nonzero continuous function $m$ satisfying
$m(x+y)=m(x)m(y)$, and an \emph{exponential polynomial} is a member of a
finite-dimensional translation-invariant subspace of $\mathcal C(G)$.

The purpose of this paper is to isolate exactly what can prevent these
properties.  The formulation is deliberately independent of a particular
structure theory for $G$.  It applies equally to discrete groups, Euclidean
groups, and mixed groups.

Let $\EP(V)$ denote the exponential polynomials in a variety $V$.  For
$\mu\in\mathcal M_c(G)$ put
\[
 V_\mu=\cl{\mu*V}.
\]
There are two mutually exclusive ways in which $\mu$ can witness the failure
of synthesizability:
\begin{enumerate}[label=\textup{(\Roman*)},leftmargin=16mm]
\item $V_\mu\ne0$ and $V_\mu$ contains no exponential;
\item $V_\mu$ contains an exponential, but $\mu*\EP(V)=0$.
\end{enumerate}
The first is the familiar failure of spectral analysis in a convolution image.
The second is a lifting obstruction: the image has a root, but the
exponential-polynomial part of $V$ does not survive in the image.  The main
theorem proves that these are the only obstructions.

The classical work of Malgrange and Ehrenpreis establishes important positive
results for principal convolution equations on Euclidean spaces
\cite{Malgrange,Ehrenpreis}.  For arbitrary LCA groups, the Principal Ideal
Theorem of Elliott and Gilbert gives the corresponding conclusion for one
convolution equation \cite{Elliott,Gilbert}.  Our aim here is different: to
state the general obstruction in a form that makes clear which
group-specific division or localization theorem is needed to obtain a
positive result for more general ideals.

The author's earlier localization method \cite{SzVarieties} describes
synthesizability through conditions on polynomial differential operators at
exponentials.  The present formulation instead separates the failure into
rootless convolution images and rooted images invisible to finite-dimensional
subvarieties.  For discrete groups, criteria involving Noetherian quotient
algebras were also studied by Sz\'ekelyhidi and Wilkens \cite{SzWilVar}.

For discrete groups the relation between finite-dimensional synthesis and
residually finite-dimensional quotient algebras was studied by Sz\'ekelyhidi
and Wilkens \cite{SzWil}.  We use weak-star closed finite-codimensional
overideals to formulate the corresponding finite-dimensional hull on an
arbitrary LCA group.  The two hulls and the convolution-image formulation
organize the rootless and finite-dimensional parts of the obstruction.
The discrete applications below also recall the characterizations of
Laczkovich and G.~Sz\'ekelyhidi \cite{LaczGS} and of Laczkovich and
L.~Sz\'ekelyhidi \cite{LaczLS}.  The finite-rank separation argument
restates the proof of \cite[Theorem~9]{SzWil} in hull language.
Non-synthesizable varieties on infinite-rank discrete groups have been
studied in earlier work, including \cite{HorvathSzWil}.

The rootless phenomenon is not merely formal.  In the analogous distributional
setting on $\mathbb R^n$, $n\ge2$, Gurevich constructed six compactly supported
distributions whose common solution space in $\mathcal C^\infty(\mathbb R^n)$
is nonzero but contains no exponential \cite{Gurevich}.  Taking its closure
in $\mathcal C(\mathbb R^n)$ gives a rootless variety in the present setting;
we justify this passage below.

\section{Varieties and the two conditions}

For $S\subseteq\mathcal M_c(G)$ and
$E\subseteq\mathcal C(G)$, set
\begin{align*}
 \Ann S&=\{f\in\mathcal C(G):\mu*f=0\text{ for every }\mu\in S\},\\
 \Ann E&=\{\mu\in\mathcal M_c(G):\mu*f=0\text{ for every }f\in E\}.
\end{align*}
If $V$ is a variety, its annihilator $I=\Ann V$ is a weak-star closed ideal of
$\mathcal M_c(G)$, and $V=\Ann I$.

The convolution conventions are
\[
 (\mu*f)(x)=\int_G f(x-y)\,d\mu(y),\qquad
 \langle\mu,f\rangle=(\mu*f)(0).
\]
For a variety $V$ we write
\[
 \EP(V)=\{\varphi\in V:\varphi\text{ is an exponential polynomial}\},
 \qquad V_{\mathrm{ep}}=\cl{\EP(V)}.
\]
Thus $V$ is \emph{synthesizable} precisely when $V=V_{\mathrm{ep}}$.

For $\mu\in\mathcal M_c(G)$, the space $V_\mu$ is again a variety and
\begin{equation}\label{eq:colon}
 \Ann V_\mu=(I:\mu):=
 \{\nu\in\mathcal M_c(G):\nu*\mu\in I\}.
\end{equation}

\begin{definition}\label{def:CL}
The variety $V$ has property \textup{(C)} if every nonzero $V_\mu$ contains
an exponential.  It has property \textup{(L)} if, whenever $V_\mu$ contains
an exponential, there are $\varphi\in\EP(V)$ and an exponential $m$ such that
\[
 \mu*\varphi=m.
\]
\end{definition}

Scalar multiples cause no issue: a nonzero scalar multiple of an exponential
can be normalized by rescaling $\varphi$.

\section{Saturation and the canonical hulls}

For an exponential $m$, let
\[
 M_m=\Ann(\C m)=\{\nu\in\mathcal M_c(G):\nu*m=0\}.
\]
For a weak-star closed ideal $I\subseteq\mathcal M_c(G)$, define its
\emph{saturation at $m$} by
\begin{equation}\label{eq:saturation}
 \Sat_m(I)=\{\mu\in\mathcal M_c(G):
 \text{there is }\sigma\notin M_m\text{ with }\sigma*\mu\in I\}.
\end{equation}
In other words, $\mu$ belongs to $\Sat_m(I)$ when it enters $I$ after
multiplication by a measure which does not vanish at the root $m$.  This is
the usual localization idea: at the root $m$, the factors
$\sigma\notin M_m$ are regarded as invertible.

Put $V=\Ann I$.  The two hulls relevant here are
\begin{equation}\label{eq:hulls}
 \Th(I)=\bigcap_m\Sat_m(I),
 \qquad
 \Fh(I)=\Ann V_{\mathrm{ep}},
\end{equation}
where the intersection ranges over all exponentials on $G$.  We call them,
respectively, the \emph{root hull} and the \emph{finite-dimensional hull}.
If $m$ is not annihilated by $I$, then $\Sat_m(I)=\mathcal M_c(G)$, so such
an $m$ does not affect the intersection defining $\Th(I)$.  The root hull
is an algebraic ideal; we do not assume that it is weak-star closed.

\begin{theorem}[Hull theorem]\label{thm:hull}
Let $I\subseteq\mathcal M_c(G)$ be a weak-star closed ideal, and set
$V=\Ann I$.  Then
\begin{align}
 V\text{ has \textup{(C)}} &\quad\Longleftrightarrow\quad \Th(I)=I,
 \label{eq:C}\\
 V\text{ has \textup{(L)}} &\quad\Longleftrightarrow\quad \Fh(I)=\Th(I),
 \label{eq:L}\\
 V\text{ is synthesizable} &\quad\Longleftrightarrow\quad \Fh(I)=I.
 \label{eq:S}
\end{align}
In particular,
\begin{equation}\label{eq:CL}
 V\text{ is synthesizable}\quad\Longleftrightarrow\quad
 \textup{(C) and \textup{(L)} hold for }V.
\end{equation}
Moreover, if $J$ ranges over the weak-star closed ideals of finite
codimension containing $I$, then
\begin{equation}\label{eq:finite-dimensional-hull}
 \Fh(I)=\bigcap_J J.
\end{equation}
\end{theorem}

\begin{proof}
If $E\subseteq V$ is a finite-dimensional variety, then $\Ann E$ is a
weak-star closed finite-codimensional ideal containing $I$.  Conversely, if
$J$ is such an overideal, annihilator duality gives a finite-dimensional
variety $\Ann J\subseteq V$ with $J=\Ann(\Ann J)$.  Taking the intersection
of these annihilators gives $\Ann V_{\mathrm{ep}}=\Fh(I)$, proving
\eqref{eq:finite-dimensional-hull}.

By \eqref{eq:colon}, an exponential $m$ belongs to $V_\mu$ if and only if
$(I:\mu)\subseteq M_m$.  This says exactly that no $\sigma\notin M_m$
satisfies $\sigma*\mu\in I$.  Thus
\begin{equation}\label{eq:image-roots}
 m\in V_\mu\quad\Longleftrightarrow\quad \mu\notin\Sat_m(I),
\end{equation}
and consequently
\begin{equation}\label{eq:rootlessness}
 \mu\in\Th(I)\quad\Longleftrightarrow\quad V_\mu\text{ contains no
 exponential}.
\end{equation}

We also have
\begin{equation}\label{eq:hull-inclusions}
 I\subseteq\Th(I)\subseteq\Fh(I).
\end{equation}
Only the second inclusion requires proof.  Let $\mu\in\Th(I)$ and
$\varphi\in\EP(V)$.  The finite-dimensional translation module generated by
$\varphi$ is a finite direct sum of its primary modules, indexed by the
exponentials which occur in it.  On the $m$-primary module, convolution by a
measure $\sigma\notin M_m$ is invertible: it is a nonzero scalar multiple of
the identity plus a nilpotent operator.  Since $\mu\in\Sat_m(I)$, choose such
a $\sigma$ with $\sigma*\mu\in I$.  It follows that $\mu$ annihilates the
$m$-primary component.  This holds for every occurring $m$, hence
$\mu*\varphi=0$.  Therefore $\mu\in\Ann V_{\mathrm{ep}}$.

The first equivalence now follows from \eqref{eq:rootlessness}: $V_\mu=0$ is
equivalent to $\mu\in I$, and a nonzero $V_\mu$ has an exponential exactly
when $\mu\notin\Th(I)$.

Suppose first that \textup{(L)} holds.  If $\mu\notin\Th(I)$, then
$V_\mu$ contains an exponential.  Hence $\mu*\varphi=m\ne0$ for some
$\varphi\in\EP(V)$, so $\mu\notin\Fh(I)$.  Together with
\eqref{eq:hull-inclusions}, this gives $\Fh(I)=\Th(I)$.

Conversely, assume $\Fh(I)=\Th(I)$ and that $V_\mu$ contains an
exponential.  By \eqref{eq:rootlessness},
$\mu\notin\Th(I)=\Fh(I)$, so $\mu*\varphi\ne0$ for some
$\varphi\in\EP(V)$.  Let $E$ be the finite-dimensional translation module
generated by $\varphi$.  The nonzero space $\mu*E$ is a finite-dimensional
translation-invariant space and hence contains an exponential.  This
exponential has the form $\mu*\psi$ for some
$\psi\in E\subseteq\EP(V)$.  After rescaling $\psi$, this is the required
lifting.  Thus \textup{(L)} holds.

Finally, $\Ann V_{\mathrm{ep}}=\Fh(I)$ and $\Ann V=I$.  The annihilator
duality for closed translation-invariant spaces therefore gives
$V=V_{\mathrm{ep}}$ if and only if $\Fh(I)=I$.  Combining this with the
first two equivalences proves \eqref{eq:CL}.
\end{proof}

\section{Principal ideals}

For $\mu\in\mathcal M_c(G)$, write
\begin{equation}\label{eq:principal-ideal}
 I_\mu=\cl{\mathcal M_c(G)*\mu}^{\,w^*}.
\end{equation}
Thus $I_\mu$ is the \emph{closed ideal generated by $\mu$}; no assertion of
algebraic closedness of the principal ideal is intended.  Annihilator duality
gives
\begin{equation}\label{eq:principal-kernel}
 \Ann I_\mu=\{f\in\mathcal C(G):\mu*f=0\}.
\end{equation}

\begin{proposition}[Hull-theoretic form of the Principal Ideal Theorem]
\label{prop:principal-reduction}
For a fixed $\mu\in\mathcal M_c(G)$, the following assertions are equivalent:
\begin{enumerate}[label=\textup{(\roman*)},leftmargin=14mm]
\item the solution variety $\Ann I_\mu$ of $\mu*f=0$ is synthesizable;
\item $\Fh(I_\mu)=I_\mu$;
\item both \textup{(C)} and \textup{(L)} hold for $\Ann I_\mu$.
\end{enumerate}
Consequently, the Principal Ideal Theorem on an LCA group $G$ says precisely
that both canonical obstructions vanish for every closed ideal of the form
\eqref{eq:principal-ideal}.
\end{proposition}

\begin{proof}
Apply Theorem~\ref{thm:hull} to the variety $\Ann I_\mu$.
\end{proof}

\begin{corollary}[Principal Ideal Theorem]
\label{cor:principal-ideal}
Let $G$ be an LCA group and let $\mu\in\mathcal M_c(G)$.  Then the variety
\[
 \{f\in\mathcal C(G):\mu*f=0\}=\Ann I_\mu
\]
is synthesizable.  Equivalently,
\[
 \Fh\bigl(\cl{\mathcal M_c(G)*\mu}^{\,w^*}\bigr)
 =\cl{\mathcal M_c(G)*\mu}^{\,w^*}.
\]
\end{corollary}

\begin{proof}
The Principal Ideal Theorem in the stated LCA-group form was proved by
Elliott and independently by Gilbert \cite[Theorem~12.9]{Elliott}
\cite[Theorem~3.2]{Gilbert}.  The equivalence with the displayed ideal
identity is Proposition~\ref{prop:principal-reduction}.
\end{proof}

Corollary~\ref{cor:principal-ideal} is a statement about one fixed
convolution equation.  It supplies no conclusion for an arbitrary
subvariety of $\Ann I_\mu$, since the corresponding overideal of $I_\mu$ need not
be closed principal and the corollary cannot be reapplied to it.  Indeed, if
every subvariety of $\Ann I_\mu$ were synthesizable for every $\mu$, then,
on taking $\mu=0$, every variety on $G$ would be synthesizable.  Thus the
Principal Ideal Theorem gives synthesizability, rather than spectral
synthesis, of a principal solution variety.

\section{Obstructions to synthesizability and spectral synthesis}

Let $V=\Ann I$ and $\mu\in\mathcal M_c(G)$ with $V_\mu\ne0$.
We call $V_\mu$ \emph{rootless} if it contains no exponential and
\emph{rooted} if it contains at least one exponential.  A rooted image is
called \emph{visible} (from $V$ through $\mu$) if
\[
 \mu*\EP(V)\ne0.
\]
Equivalently, it is visible if there are $\varphi\in\EP(V)$ and an
exponential $m$ such that $\mu*\varphi=m$.  A rooted image is
\emph{invisible} if
\[
 \mu*\EP(V)=0.
\]
Thus an invisible image does contain an exponential, but that exponential is
not detected by the exponential-polynomial part of the original variety.  It
does not mean that the exponential is absent from $V_\mu$ or from $V$.

\begin{theorem}[The two-obstruction theorem]\label{thm:obstruction}
Let $V=\Ann I$ be a variety on an LCA group $G$.
\begin{enumerate}[label=\textup{(\roman*)},leftmargin=14mm]
\item For $\mu\in\mathcal M_c(G)$,
\[
 \mu\in\Th(I)\setminus I
 \quad\Longleftrightarrow\quad
 V_\mu\text{ is rootless}.
\]
\item For $\mu\in\mathcal M_c(G)$,
\[
 \mu\in\Fh(I)\setminus\Th(I)
 \quad\Longleftrightarrow\quad
 V_\mu\text{ is rooted and invisible}.
\]
\item The variety $V$ is not synthesizable if and only if one of the two
types of witnesses in \textup{(i)} and \textup{(ii)} exists.
\end{enumerate}
Moreover, there is a natural exact sequence
\begin{equation}\label{eq:exact}
 0\longrightarrow \Th(I)/I\longrightarrow \Fh(I)/I
 \longrightarrow \Fh(I)/\Th(I)\longrightarrow0.
\end{equation}
\end{theorem}

\begin{proof}
By \eqref{eq:rootlessness}, $\mu\in\Th(I)$ means precisely that $V_\mu$ has no
exponential.  Also, $V_\mu=0$ if and only if $\mu\in I$.  This proves
\textup{(i)}.  By definition, $\mu\in\Fh(I)$ is equivalent to
$\mu*\EP(V)=0$, while $\mu\notin\Th(I)$ is equivalent to the existence of
an exponential in $V_\mu$.  This proves \textup{(ii)}.  Part \textup{(iii)}
and \eqref{eq:exact} now follow from \eqref{eq:hull-inclusions} and
Theorem~\ref{thm:hull}.
\end{proof}

The three quotient spaces in \eqref{eq:exact} have distinct roles:
\begin{align*}
 \Th(I)/I&\quad\text{is the rootless obstruction},\\
 \Fh(I)/\Th(I)&\quad\text{is the rooted invisible obstruction},
\end{align*}
whereas $\Fh(I)/I$ is the total obstruction to synthesizability.  The exact
sequence expresses the total obstruction as an extension of the two elementary
ones.  It splits as a sequence of complex vector spaces, but no preferred
splitting, or splitting as a sequence of $\mathcal M_c(G)$-modules, follows
from exactness.  No closedness of $\Th(I)$ is needed here.

We now turn to the hereditary questions.  We say that $V$ has
\emph{spectral analysis} if every nonzero
subvariety of $V$ contains an exponential.  It has \emph{spectral synthesis}
if every subvariety of $V$ is synthesizable.  Subvarieties of
$V=\Ann I$ correspond, by annihilators, to weak-star closed overideals
$J\supseteq I$.

\begin{theorem}[Hereditary obstruction theorem]\label{thm:hereditary}
For a variety $V=\Ann I$ on $G$,
\begin{align*}
 V\text{ has spectral analysis}
 &\quad\Longleftrightarrow\quad
 \Th(J)=J\quad\text{for every weak-star closed ideal }J\supseteq I,\\
 V\text{ has spectral synthesis}
 &\quad\Longleftrightarrow\quad
 \Fh(J)=J\quad\text{for every weak-star closed ideal }J\supseteq I.
\end{align*}
Consequently, assuming spectral analysis for $V$, a failure of spectral
synthesis is witnessed by a subvariety $W\subseteq V$ and a measure $\mu$
such that $W_\mu$ is rooted and invisible from $W$.
\end{theorem}

\begin{proof}
Let $W=\Ann J$ range over the subvarieties of $V$.  If spectral analysis
holds for $V$, every nonzero convolution image of $W$ is a nonzero subvariety
of $V$ and hence contains an exponential; thus $W$ has \textup{(C)}.
Conversely, if every such $W$ has \textup{(C)}, taking
$\mu=\delta_0$ shows that every nonzero $W$ contains an exponential.
The first equivalence now follows from Theorem~\ref{thm:hull}.  The second
equivalence follows by applying the same theorem to every $W$.  The final
assertion follows from Theorem~\ref{thm:obstruction}.
\end{proof}

\section{Discrete groups}

Write $\mathfrak c=|\mathbb R|$ for the cardinality of the continuum.
For a discrete abelian group $D$, we identify $\mathcal M_c(D)$ with the
group algebra $\C[D]$.  Every linear functional on $\C[D]$ is represented
by a function on $D$, so every linear subspace of $\C[D]$ is weak-star closed.

\begin{lemma}[A cardinal Nullstellensatz]\label{lem:cardinal-nullstellensatz}
Let $R$ be a commutative unital $\C$-algebra generated by fewer than
$\mathfrak c$ elements.
Then, for every maximal ideal $\mathfrak m$ of $R$,
\[
 R/\mathfrak m=\C.
\]
\end{lemma}

\begin{proof}
Put $K=R/\mathfrak m$.  If $R$ has $\kappa<\mathfrak c$ generators, its
$\C$-vector-space dimension is at most $\max\{\aleph_0,\kappa\}$ and is
therefore smaller than $\mathfrak c$.  The same holds for $K$.  If
$u\in K$ were transcendental over $\C$, multiplication
by $u$ would make $K$ into a nonzero vector space over $\C(t)$: every nonzero
polynomial in $u$ is invertible in the field $K$.  This is impossible, since
the functions
\[
 \frac{1}{t-a}\qquad(a\in\C)
\]
are linearly independent over $\C$.  Hence every element of $K$ is algebraic
over $\C$, and the algebraic closedness of $\C$ gives $K=\C$.
\end{proof}

\begin{lemma}\label{lem:torsion-free-group-algebra}
Let $T$ be a torsion abelian group and let $F$ be a free abelian group of rank
smaller than $\mathfrak c$.  Every maximal ideal of
\[
 \C[T\oplus F]
\]
has residue field $\C$.
\end{lemma}

\begin{proof}
Let $\mathfrak n$ be a maximal ideal and put
$K=\C[T\oplus F]/\mathfrak n$.  The image in $K$ of every element of $T$ is
a root of unity and hence belongs to $\C$.  Thus $K$ is generated as a
$\C$-algebra by the images of a free basis of $F$ and their inverses.  It is
therefore generated by fewer than $\mathfrak c$ elements, and
Lemma~\ref{lem:cardinal-nullstellensatz} gives $K=\C$.
\end{proof}

\begin{theorem}[The discrete root-hull theorem]\label{thm:discrete-root-hull}
Let $D$ be a discrete abelian group with torsion-free rank
\[
 r_0(D)<\mathfrak c.
\]
Then
\[
 \Th(J)=J
\]
for every weak-star closed ideal $J\subseteq\mathcal M_c(D)$.
\end{theorem}

\begin{proof}
Identify $\mathcal M_c(D)$ with the group algebra $\C[D]$, and let $T$ be the
torsion subgroup of $D$.  Choose a maximal independent family in $D/T$, and
let $F$ be the free subgroup of $D$ generated by representatives of this
family.  Then $F\cap T=\{0\}$, the rank of $F$ is $r_0(D)$, and every
$x\in D$ has a positive multiple in
\[
 H=T\oplus F.
\]
Consequently, $\C[D]$ is integral over $\C[H]$: the group element
$\delta_x$ satisfies a monic equation
\[
 X^n-\delta_{nx}=0
\]
with coefficient $\delta_{nx}\in\C[H]$.

Let $\mu\notin J$ and set
\[
 K=(J:\mu)=\{\nu\in\mathcal M_c(D):\nu*\mu\in J\}.
\]
This is a proper ideal.  Choose a maximal ideal $\mathfrak M$ of $\C[D]$
containing $K$.  By integrality, the contraction
\[
 \mathfrak m=\mathfrak M\cap\C[H]
\]
is maximal.  Lemma~\ref{lem:torsion-free-group-algebra} gives
$\C[H]/\mathfrak m=\C$.  Since
$\C[D]/\mathfrak M$ is an integral field extension of this copy of $\C$, it
is also equal to $\C$.  Hence there is a homomorphism
\[
 \chi:\C[D]\longrightarrow\C
\]
with kernel $\mathfrak M$.

Define
\[
 m(x)=\chi(\delta_{-x})\qquad(x\in D).
\]
Then $m$ is an exponential and $\ker\chi=M_m$.  Since
$K\subseteq M_m$, equation~\eqref{eq:colon} gives
\[
 m\in\Ann K=V_\mu.
\]
Thus $\mu\notin\Sat_m(J)$ and hence $\mu\notin\Th(J)$.  We have proved
$\Th(J)\subseteq J$; the reverse inclusion is automatic.
\end{proof}

\begin{corollary}[Discrete root-hull characterization]
\label{cor:discrete-root-hull-characterization}
For a discrete abelian group $D$, the following are equivalent:
\begin{enumerate}[label=\textup{(\roman*)},leftmargin=12mm]
\item $r_0(D)<\mathfrak c$;
\item $\Th(J)=J$ for every weak-star closed ideal
      $J\subseteq\mathcal M_c(D)$.
\end{enumerate}
In fact, in \textup{(ii)} ``weak-star closed'' may be omitted.
\end{corollary}

\begin{proof}
The implication \textup{(i)}$\Rightarrow$\textup{(ii)} is
Theorem~\ref{thm:discrete-root-hull}.  Conversely, suppose that
$r_0(D)\geq\mathfrak c$.  Choose independent elements $x_a\in D$ indexed
by $a\in\C$, and let $H$ be the free subgroup they generate.  Put
$K=\overline{\C(t)}$, an algebraic closure of $\C(t)$, and define a
homomorphism $H\to K^\times$ by $x_a\mapsto t-a$.  Since $K^\times$ is
divisible, this homomorphism extends to $D$.  Indeed, one may extend it
one generator at a time, taking a required root in $K^\times$, and then
apply Zorn's lemma.

The resulting algebra homomorphism $\chi:\C[D]\to K$ has image containing
$t$ and $(t-a)^{-1}$ for every $a\in\C$.  Its image therefore contains
$\C(t)$.  Since every element of $K$ is algebraic over $\C(t)$, the image
is a field.  Hence $J=\ker\chi$ is a proper maximal ideal.  There is no
$\C$-algebra homomorphism $\C[D]/J\to\C$: the image of $t$ would be some
$a\in\C$, although $t-a$ is invertible in the quotient.

The variety $V=\Ann J$ is nonzero by annihilator duality.  If it contained
an exponential $m$, evaluation at $m$ would induce a $\C$-algebra
homomorphism $\C[D]/J\to\C$, a contradiction.  Thus $V$ is rootless, and
\eqref{eq:rootlessness} gives $\delta_0\in\Th(J)\setminus J$.  This proves
the converse.
\end{proof}

\begin{corollary}[Laczkovich--G.~Sz\'ekelyhidi]\label{cor:discrete-analysis}
For a discrete abelian group $D$, spectral analysis holds on $D$ if and only
if
\[
 r_0(D)<\mathfrak c.
\]
\end{corollary}

\begin{proof}
Apply Theorem~\ref{thm:hereditary} to $V=\mathcal C(D)$, whose annihilator is
zero, and use Corollary~\ref{cor:discrete-root-hull-characterization}.  This
is the ideal-theoretic form of the theorem of Laczkovich and
G.~Sz\'ekelyhidi \cite{LaczGS}.
\end{proof}

\begin{proposition}[Finite-jet separation]\label{prop:finite-jet}
Let $D$ be a discrete abelian group of finite torsion-free rank.  Then
$\Fh(J)=J$ for every ideal $J\subseteq\mathcal M_c(D)$.
\end{proposition}

\begin{proof}
Put $R=\C[D]$ and let $\mu\notin J$.  By
Theorem~\ref{thm:discrete-root-hull} and \eqref{eq:rootlessness},
the variety $V_\mu$, where $V=\Ann J$, contains an exponential $m$.
Consequently, the proper colon ideal $(J:\mu)$ is contained in the
exponential maximal ideal $M_m$.  Thus the image of $\mu$ in the
localization $R_{M_m}$ does not belong to $JR_{M_m}$: otherwise some
$\sigma\notin M_m$ would satisfy $\sigma*\mu\in J$.

By the local Noetherian theorem for group rings of finite torsion-free
rank, $R_{M_m}$ is Noetherian; see Lantz \cite[Proposition~1(1)]{Lantz}.
The conditions in that proposition involving prime integers are vacuous here,
since every nonzero integer is a unit.  Its residue field is $\C$.  Krull's intersection theorem applied to the
Noetherian local ring $R_{M_m}/JR_{M_m}$ gives an integer $r\ge1$ such
that the image of $\mu$ is nonzero in
\[
 Q=R_{M_m}/\bigl(JR_{M_m}+(M_mR_{M_m})^r\bigr).
\]
The algebra $Q$ is finite-dimensional over $\C$: its maximal ideal is
finitely generated and nilpotent, and its residue field is $\C$.
The kernel of the natural map $R\to Q$ is therefore a finite-codimensional
ideal containing $J$ but not $\mu$.  It is weak-star closed because $D$ is
discrete.  The finite-dimensional hull formula \eqref{eq:finite-dimensional-hull}
now shows that
$\mu\notin\Fh(J)$.

This is the local Noetherian and finite-dimensional quotient argument of
\cite[Theorem~9]{SzWil}, expressed using the finite-dimensional hull.
\end{proof}

\begin{example}[A rooted invisible image]\label{ex:quadratic}
Let $D$ be a discrete abelian group of infinite torsion-free rank.  Choose
independent elements $x_1,x_2,\ldots$ of $D$, extend their images to a
$\Q$-basis of $\Q\otimes_{\Z}D$, and let $a_j:D\to\Q$ be the corresponding
coordinate homomorphisms.  Define
\[
 q(x)=\sum_{j\ge1}a_j(x)^2.
\]
Every sum is finite.  Let $W$ be the space of functions $x\mapsto\ell(x)+b$,
where $\ell\in\operatorname{Hom}(D,\C)$ and $b\in\C$, and set
$V=\C q+W$.  Then $V$ has spectral analysis but is not synthesizable.
More precisely, with
\[
 \mu=\delta_{x_1}+\delta_{-x_1}-2\delta_0,
\]
the image $V_\mu=\C1$ is rooted and invisible from $V$.
\end{example}

\begin{proof}
The identity
\[
 q(x+y)-q(x)=2\sum_{j\ge1}a_j(x)a_j(y)+q(y)
\]
shows that $V$ is translation-invariant.  The space $W$ is closed in the
topology of pointwise convergence.  For $cq+\ell+b\in V$, the coefficient
$c$ is recovered from
\[
 2c=f(2x_1)-2f(x_1)+f(0).
\]
It follows that $V$ is closed and hence is a variety.

Every nonzero subvariety of $V$ contains $1$: for a member with nonzero
$q$-coefficient, two differences in the $x_1$ direction give a nonzero
constant; for a nonconstant member of $W$, one suitable difference does
the same.  Thus $V$ has spectral analysis.

Every member of $W$ is an exponential polynomial.  On the other hand, if
$c\ne0$, the differences of $cq+\ell+b$ in the directions $x_j$ are
\[
 2c\,a_j+c+\ell(x_j)\qquad(j\ge1).
\]
They are linearly independent: evaluate a finite linear relation first at
$0$ and then at each $x_j$.  Thus no member with nonzero $q$-coefficient
has a finite-dimensional translation module, and $\EP(V)=W$.

Finally, $\mu*W=0$ and $\mu*q=2$.  Therefore
$V_\mu=\C1$ is rooted, while $\mu*\EP(V)=0$.
\end{proof}

\begin{corollary}[Discrete finite-jet characterization]
\label{cor:discrete-finite-jet-characterization}
For a discrete abelian group $D$, the following are equivalent:
\begin{enumerate}[label=\textup{(\roman*)},leftmargin=12mm]
\item $r_0(D)<\infty$;
\item $\Fh(J)=J$ for every ideal $J\subseteq\mathcal M_c(D)$.
\end{enumerate}
Consequently, spectral synthesis holds on $D$ if and only if $r_0(D)$ is
finite, the theorem of Laczkovich and L.~Sz\'ekelyhidi \cite{LaczLS}.
\end{corollary}

\begin{proof}
Proposition~\ref{prop:finite-jet} gives \textup{(i)}$\Rightarrow$\textup{(ii)}.
If $r_0(D)$ is infinite, Example~\ref{ex:quadratic} gives a variety $V$ and a
measure $\mu\in\Fh(\Ann V)\setminus\Ann V$, so \textup{(ii)} fails.  The
last assertion follows from Theorem~\ref{thm:hereditary}.
\end{proof}

\begin{corollary}\label{cor:no-global}
On arbitrary LCA groups, neither \textup{(C)} nor spectral analysis alone
implies synthesizability.  In particular, \textup{(C)} does not always imply
\textup{(L)}.
\end{corollary}

\begin{proof}
Apply Example~\ref{ex:quadratic} on an infinite-rank discrete abelian group.
\end{proof}

\section{Applications on LCA groups}

\begin{remark}[The real line]\label{rem:real-line}
For every weak-star closed ideal $J\subseteq\mathcal M_c(\mathbb R)$,
Schwartz's theorem gives
\[
 \Fh(J)=J.
\]
Indeed, for $V=\Ann J$, one has $V_{\mathrm{ep}}=V$, and hence
$\Fh(J)=\Ann V_{\mathrm{ep}}=\Ann V=J$.  Conversely, this equality for all
closed ideals is equivalent, by Theorem~\ref{thm:hereditary}, to spectral
synthesis on $\mathbb R$.  Thus the equality is the ideal-theoretic form of
Schwartz's one-dimensional division and approximation theorem; it does not
follow from the abstract hull formalism alone \cite{Schwartz}.
\end{remark}

\begin{proposition}[The Gurevich obstruction in $\mathcal C(\mathbb R^n)$]
\label{prop:gurevich}
For $n\geq2$ there is a nonzero rootless variety $V$ on $\mathbb R^n$.
Consequently, for its annihilator $J$ in $\mathcal M_c(\mathbb R^n)$,
$\Th(J)\ne J$.
\end{proposition}

\begin{proof}
Let $W\subseteq\mathcal C^\infty(\mathbb R^n)$ be Gurevich's nonzero
translation-invariant closed space with no exponential, and set
$V=\overline W^{\mathcal C(\mathbb R^n)}$.  It suffices to show
\[
 V\cap\mathcal C^\infty(\mathbb R^n)=W.
\]
For $f\in V$, choose a net in $W$ converging to $f$ uniformly on compact
sets.  Convolution with a fixed compactly supported smooth function sends
this net to one converging in the $\mathcal C^\infty$ topology; the
convolutions of members of $W$ lie in $W$, by translation invariance and
closedness.  If $f$ is smooth, convolution with a smooth compactly supported
approximate identity therefore gives a net in $W$ converging to $f$ in
$\mathcal C^\infty$, proving the claim.  Thus $V$ is nonzero and rootless.
Taking $\mu=\delta_0$ in \eqref{eq:rootlessness} yields
$\delta_0\in\Th(J)\setminus J$.
\end{proof}

\begin{definition}
We say that an LCA group $G$ has the \emph{global lifting property} if
\[
 \Fh(I)=\Th(I)
\]
for every weak-star closed ideal $I\subseteq\mathcal M_c(G)$.
\end{definition}

\begin{corollary}\label{cor:global-lifting}
Let $G$ be an LCA group with the global lifting property.
\begin{enumerate}[label=\textup{(\roman*)},leftmargin=14mm]
\item Every variety on $G$ with property \textup{(C)} is synthesizable.
\item Every variety on $G$ with spectral analysis is synthesizable and has
spectral synthesis.
\end{enumerate}
\end{corollary}

\begin{proof}
For \textup{(i)}, combine \eqref{eq:C}, \eqref{eq:L}, and \eqref{eq:S}.
If $V$ has spectral analysis, every subvariety of $V$ has
property \textup{(C)}.  Part \textup{(i)} applied to each such subvariety
gives \textup{(ii)}.
\end{proof}

\begin{corollary}[Examples of groups with spectral synthesis]
\label{cor:known-examples}
Suppose that $G$ is the real line, a compact abelian group, or a discrete
abelian group of finite torsion-free rank.  Then
\[
 \Fh(I)=\Th(I)=I
\]
for every weak-star closed ideal $I\subseteq\mathcal M_c(G)$.  In particular,
spectral synthesis holds for every variety on $G$, so spectral analysis for a
variety on $G$ implies both synthesizability and spectral synthesis.
\end{corollary}

\begin{proof}
For $G=\mathbb R$ this follows from Schwartz's theorem, as explained in
Remark~\ref{rem:real-line}; for discrete $G$ of finite torsion-free rank it
follows from Proposition~\ref{prop:finite-jet}.  In both cases
\eqref{eq:hull-inclusions} gives $I=\Th(I)=\Fh(I)$.

Now let $G$ be compact.  For a continuous character $m$ of $G$, normalized
Haar measure gives a projection
\[
 P_m f(x)=\int_G\overline{m(y)}f(x+y)\,dy
 =m(x)\int_G\overline{m(y)}f(y)\,dy.
\]
If $V$ is a variety and $f\in V$, then $P_m f\in V$, since the integral is a
limit of finite linear combinations of translates of $f$.  Hence $P_m f$
belongs to a finite-dimensional subvariety of $V$.  If a continuous linear
functional $\ell$ annihilates all finite-dimensional subvarieties of $V$,
then for each $f\in V$ the continuous function $y\mapsto\ell(f(\cdot+y))$
has all Fourier coefficients zero: these coefficients are $\ell(P_m f)$.
Uniqueness of Fourier coefficients on a compact abelian group yields
$\ell(f)=0$.  Hahn--Banach separation shows that every variety on $G$ is
synthesizable.  Thus $\Fh(I)=I$ for every weak-star closed ideal $I$, and
\eqref{eq:hull-inclusions} completes the proof.
\end{proof}

\section{Concluding formulation}

For a class of LCA groups, the remaining positive problem is now precise.
One has to prove, for the relevant weak-star closed ideals $I$, the equality
\[
 \Fh(I)=\Th(I).
\]
Equivalently, whenever a convolution image contains an exponential, it
contains at least one exponential admitting a finite-dimensional lift from the
original variety.  Any division, contraction, or localization theorem which
establishes this equality eliminates rooted invisible images.  In such a
class, property \textup{(C)} becomes the exact criterion for
synthesizability; its hereditary counterpart becomes the exact criterion for
spectral synthesis.

The middle quotient $\Fh(I)/I$ in \eqref{eq:exact} is the total obstruction.
Its subquotient $\Th(I)/I$ and quotient $\Fh(I)/\Th(I)$ isolate the rootless
and rooted invisible obstructions, respectively.

\section*{Acknowledgement}
Supported by the University of Debrecen Program for Scientific Publication.

\section*{Acknowledgement of AI assistance}
In 2026 the author used OpenAI's ChatGPT (\url{https://chatgpt.com/}) and
Codex (\url{https://openai.com/codex/}) to explore and discuss candidate
arguments, review manuscript materials, and assist in drafting and editing
this article.  The author is responsible for the final content.

\end{document}